\documentclass[10pt]{article}

\usepackage{indentfirst}
\usepackage[a4paper,margin=1in]{geometry}
\usepackage{fontspec}
\usepackage{microtype}
\usepackage{amsmath,amssymb,amsthm,mathtools}
\usepackage{booktabs,array}
\usepackage{hyperref}
\hypersetup{colorlinks=true,linkcolor=blue,citecolor=blue,urlcolor=blue}
\usepackage{enumitem}
\setlist{nosep}
\allowdisplaybreaks

\newtheorem{theorem}{Theorem}[section]
\newtheorem{lemma}{Lemma}[section]
\newtheorem{proposition}{Proposition}[section]

\theoremstyle{remark}

\theoremstyle{definition}
\newtheorem{question}{Question}[section]

\newcommand{\ex}{\operatorname{ex}}
\newcommand{\phat}{\widehat{p}}
\newcommand{\Anc}{\operatorname{Anc}}
\newcommand{\vx}{\boldsymbol{x}}

\title{The maximum number of $P_{2r}$ copies in $P_{2\ell}$-free graphs}

\author{Zhuoran HAN, Yaojun CHEN\footnote{Corresponding author. Email: yaojunc@nju.edu.cn}
	\\
	{\small School of Mathematics, Nanjing University, Nanjing 210093, China}
	}
\date{}

\begin{document}
\maketitle

\begin{abstract}
	Let $P_k$ denote the path on $k$ vertices. For integers $1\le r<\ell$, the generalized Tur\'an number $\ex(n,P_{2r},P_{2\ell})$ is the maximum number of copies of $P_{2r}$ in an $n$-vertex $P_{2\ell}$-free graph. The case $r=1$ was completely solved by Faudree and Schelp (1975). Then Gy\H{o}ri, Salia, Tompkins, and Zamora (2019) determined
	the case $r=2$ for all sufficiently large $n$ and gave general upper bounds for $r\ge3$. In this paper, we determine $\ex(n,P_{2r},P_{2\ell})$
	for all integers $3\le r<\ell$ and
	$n\ge c_r(\ell-1)^3$, where $c_r$ depends only on $r$. We also characterize  the unique extremal graph and establish a stability result.

\end{abstract}

\medskip

\section{Introduction}\label{sec:introduction}

All graphs in this paper are finite, simple, and undirected, and all
subgraph copies are not necessarily induced. Write $P_k$ and $C_k$
for the path and the cycle on $k$ vertices, respectively. The length
of a path is its number of edges. For graphs $H$ and $G$, let
$N(H,G)$ denote the number of unlabeled copies of $H$ in $G$.
In particular, a path and its reversal are counted only once.
The generalized Tur\'an number is defined by
\[
 \ex(n,H,F)=\max\{N(H,G):|V(G)|=n,\ G\text{ is }F\text{-free}\}.
\]

For integers $1\le r<\ell$, we consider
$\ex(n,P_{2r},P_{2\ell})$. Throughout the paper, set
\[
 t=\ell-1,
 \qquad
 S_{n,t}=K_t\vee I_{n-t},
\]
where $K_m$ and $I_m$ denote the complete and empty graphs on $m$
vertices, respectively, and $\vee$ denotes the join of two
vertex-disjoint graphs. For every nonnegative integer
$j$, write
\[
 (x)_j=x(x-1)\cdots(x-j+1),\qquad (x)_0=1.
\]
For nonnegative integers $x<j$, we use the convention $(x)_j=0$.

When $r=1$, the problem is the classical path Tur\'an problem.
Erd\H{o}s and Gallai~\cite{ErdosGallai} proved that
every $n$-vertex $P_{2\ell}$-free graph has at most $(\ell-1)n$
edges. Faudree and Schelp~\cite{FaudreeSchelp} determined the exact
value for every $n$ and characterized all extremal graphs. Write
$n=q(2\ell-1)+s$, where $0\le s<2\ell-1$. Then
\[
 \ex(n,P_2,P_{2\ell})
 =q\binom{2\ell-1}{2}+\binom{s}{2}.
\]
The disjoint union $qK_{2\ell-1}\cup K_s$ is always extremal, with
$K_s$ omitted when $s=0$. The extremal graph is nonunique if and only
if $q\ge1$ and $s\in\{\ell-1,\ell\}$; in that case, the remaining
extremal graphs are precisely
\[
 (q-j)K_{2\ell-1}\cup S_{j(2\ell-1)+s,t},
 \qquad 1\le j\le q.
\]

When $r=2$, Gy\H{o}ri, Salia, Tompkins, and
Zamora~\cite{GyoriSaliaTompkinsZamora} proved that, for
every fixed $\ell\ge3$ and all sufficiently large $n$, the unique
extremal graph is $S_{n,t}$. In their notation, a path is indexed by
its number of edges, so their $P_3$ and $P_{2\ell-1}$ correspond to
our $P_4$ and $P_{2\ell}$, respectively. Counting according to the
number of clique vertices used by the path gives
\[
 \ex(n,P_4,P_{2\ell})
 =\frac32(t)_2(n-t)_2+2(t)_3(n-t)+\frac12(t)_4.
\]
For fixed $\ell$, the graph $qK_{2\ell-1}\cup K_s$ contains only
$O_\ell(n)$ copies of $P_4$, whereas $S_{n,t}$ contains
$\Theta_\ell(n^2)$ copies. It is therefore natural to ask whether
$S_{n,t}$ remains the unique extremal graph for $3\le r<\ell$.

From now on, assume that $3\le r<\ell$. Alon and
Shikhelman~\cite{AlonShikhelman} determined the order of
magnitude of the generalized Tur\'an number for any two fixed trees.
In the present setting, an oriented copy of $P_{2r}$ is determined
by its edges in positions $1,3,\ldots,2r-1$, together with their
orientations. The preceding edge bound therefore gives at most
$(2tn)^r$ ordered paths. On the other hand, the paths alternating
between the two parts of $S_{n,t}$ already give
$\Theta_{r,\ell}(n^r)$ copies. Gy\H{o}ri et al.~\cite{GyoriSaliaTompkinsZamora}
obtained a sharper upper bound. Taking their two parameters to be
$r-1$ and $2\ell-1$ gives
\[
 \ex(n,P_{2r},P_{2\ell})
 \le\frac{r+1}{2}\left(\ell-\frac12\right)^r n^r
     +O_{r,\ell}(n^{r-1}).
\]
Gerbner and Palmer~\cite{GerbnerPalmer} listed
$\ex(n,P_6,P_8)$ as the first unresolved case of the path-counting
problem at that time.  

Our main result gives the exact value and the unique extremal graph.

\begin{theorem}\label{thm:main}
For every integer $r\ge3$, there exists a constant $c_r$ such that,
for all integers $\ell>r$ and $n\ge c_rt^3$,
\begin{equation}\label{eq:exact-formula}
 \ex(n,P_{2r},P_{2\ell})
 =\frac12\sum_{k=r}^{\min\{t,2r\}}
   \binom{k+1}{2r-k}(t)_k(n-t)_{2r-k}.
\end{equation}
Moreover, $S_{n,t}$ is the unique extremal graph up to isomorphism.
\end{theorem}

For $r=2$, the right-hand side of \eqref{eq:exact-formula} is exactly
the formula for $P_4$ given above. Thus, together with
\cite{GyoriSaliaTompkinsZamora}, Theorem~\ref{thm:main}
shows that \eqref{eq:exact-formula} and the uniqueness of the
extremal graph hold for every fixed pair $2\le r<\ell$ and all
sufficiently large $n$.

When $\ell=r+1$, the sum contains only the term $k=r$, and hence
\[
 \ex(n,P_{2r},P_{2r+2})
 =\frac{(r+1)r!}{2}(n-r)_r
\]
for all sufficiently large $n$. In particular,
$\ex(n,P_6,P_8)=12(n-3)_3$.

We also establish the following stability result.

\begin{theorem}\label{thm:stability}
Fix integers $3\le r<\ell$. Let $G_n$ be an $n$-vertex
$P_{2\ell}$-free graph satisfying
\[
 N(P_{2r},G_n)
 \ge\ex(n,P_{2r},P_{2\ell})-o(n^r).
\]
For all sufficiently large $n$, the graph $G_n$ contains a
$t$-vertex clique whose common neighborhood is an independent set
of size $n-o(n)$. In particular, $G_n$ contains an induced subgraph
isomorphic to $S_{m,t}$, where $m=n-o(n)$.
\end{theorem}

The rest of the paper is organized as follows.
Section~\ref{sec:candidate} counts paths in the candidate graph and
states the main counting lemma. Section~\ref{sec:dfs} proves this
lemma using a depth-first search tree. In Section~\ref{sec:proofs},
we prove Theorems~\ref{thm:main} and~\ref{thm:stability}.
Section~\ref{sec:conclusion} concludes with a question concerning
the threshold for the exact result.

\section{The candidate graph and the main counting lemma}
\label{sec:candidate}

For a graph $G$, write $V(G)$ and $E(G)$ for its vertex set and edge
set, respectively, and let $N_G(v)$ denote the open neighborhood of a
vertex $v$. For $U\subseteq V(G)$, write $G[U]$ for the subgraph
induced by $U$, and set $G-U=G[V(G)\setminus U]$. A set
$U\subseteq V(G)$ is a \emph{vertex cover} if every edge of $G$ has an
endpoint in $U$. Let $\tau(G)$ denote the minimum size of a vertex cover
of $G$.

Throughout the rest of the paper, let
\[
 \phat(G)=2N(P_{2r},G).
\]
Thus $\phat(G)$ counts ordered $2r$-tuples of distinct vertices in
which consecutive vertices are adjacent. Set
\[
 \alpha=(r+1)(t)_r,
 \qquad
 \beta=(t-1)_{r-1}.
\]
Then $\alpha=(r+1)t\beta$, and $\beta>0$ since $t\ge r$.
The notation $O_r(\cdot)$ indicates that the implicit constant depends
only on $r$, whereas $O_{r,t}(\cdot)$ allows dependence on both $r$ and
$t$.

\begin{proposition}\label{prop:candidate}
Let $n\ge t$. Then $S_{n,t}$ is $P_{2t+2}$-free, and
\[
 f(n):=\phat(S_{n,t})
 =\sum_{j=0}^{r}\binom{2r-j+1}{j}(t)_{2r-j}(n-t)_j.
\]
Moreover, if $n\ge t+r$, then every edge of $S_{n,t}$ belongs to a
copy of $P_{2r}$.
\end{proposition}

\begin{proof}
Let $U$ and $V$ be the vertex sets of the clique and the independent
set in $S_{n,t}$, respectively. Any path uses at most one more vertex
of $V$ than of $U$, and hence has at most $2t+1$ vertices.

Consider an ordered copy of $P_{2r}$ containing exactly $j$ vertices
of $V$. Since no two vertices of $V$ are consecutive on the path,
we have $j\le r$. First order the $2r-j$ distinct vertices from $U$.
Choose $j$ of the $2r-j+1$ gaps before, between, and after these
vertices, and place a distinct vertex of $V$ in each chosen gap, in
order. Every ordered path is counted exactly once. Summing over $j$
gives the stated formula. Substituting $k=2r-j$ shows that $f(n)/2$
is the right-hand side of~\eqref{eq:exact-formula}.

Now suppose $n\ge t+r$, so that each part contains at least $r$
vertices. Any prescribed edge between $U$ and $V$ can be the first
edge of a path alternating between $r$ vertices from each part. For a
prescribed edge inside $U$, choose and order $r$ vertices of $U$ with
the endpoints of this edge first. Leave the gap between these two
vertices empty, and place a distinct vertex of $V$ in each of the
remaining $r$ gaps. The resulting copy of $P_{2r}$ contains the
prescribed edge.
\end{proof}

The term with $j=r$ in Proposition~\ref{prop:candidate} is
$\alpha(n-t)_r$. Consequently, for fixed $r$ and $t$,
\[
 f(n)=\alpha n^r+O_{r,t}(n^{r-1}).
\]
Let $G$ be an $n$-vertex graph with $n\ge t$. If $\tau(G)\le t$,
extend a minimum vertex cover to a set of size $t$. Its complement is
independent, so $G$ is a spanning subgraph of $S_{n,t}$. Thus, the difficulty lies in the case $\tau(G)>t$. The following lemma gives an upper bound for connected graphs with $\tau(G)>t$. 

\begin{lemma}\label{lem:gap}
Let $G$ be a connected $n$-vertex $P_{2t+2}$-free graph with
$\tau(G)>t$. Then
\begin{equation}\label{eq:gap}
 \phat(G)\le (\alpha-\beta)n^r+O_r(t^{r+2}n^{r-1}).
\end{equation}
\end{lemma}

The proof of Lemma~\ref{lem:gap} proceeds in three steps.
First, we use a depth-first search tree to select $r$
representative vertices from each ordered path. We show that,
after removing a small number of exceptional paths, the
remaining paths satisfy the conditions needed for the counting
argument. Next, we can extend paths using common neighbors.
Since $G$ contains no $P_{2t+2}$, the choices for the remaining
vertices are restricted, which in turn allows us to bound
the number of paths. Finally, we estimate the number of
retained paths with each fixed representative sequence and
sum over all possible sequences. Adding back the exceptional
paths gives \eqref{eq:gap}.

\section{Path counting on a depth-first search tree}
\label{sec:dfs}

Throughout this section, let $G$ satisfy the hypotheses of
Lemma~\ref{lem:gap}. Our proof combines the matching-based counting approach in
\cite{GyoriSaliaTompkinsZamora} with the ancestor relation
in a depth-first search tree. The use of common neighbors to insert
vertices into a path also appears in
\cite{ZhaoWangOdd}.

\subsection{Representative sequences and exceptional paths}

Perform a depth-first search in $G$, starting at
an arbitrary vertex, and let $T$ be the resulting rooted spanning
tree. For $v\in V(G)$, let $\Anc(v)$ be the vertex set
of the tree path from the root to $v$, including $v$ itself. Write
$T_v$ for the subtree consisting of $v$ and all its descendants.
Two vertices are \emph{comparable} if one belongs to the ancestor
set of the other.

Every edge of $G$ joins two comparable vertices. Indeed, if $u$ is
discovered before its neighbor $v$, the search visits $v$ before
finishing the exploration from $u$, so $v$ is a descendant of $u$.
Set $L=2t+1$. Since $G$ is $P_{2t+2}$-free, every tree path starting
at the root has at most $L$ vertices. Hence
$|\Anc(v)|\le L$ for every $v\in V(G)$.

Given an ordered path $P=(v_1,\ldots,v_{2r})$, partition it into the
$r$ ordered pairs
\[
 (v_1,v_2),\ (v_3,v_4),\ \ldots,\ (v_{2r-1},v_{2r}).
\]
These pairs correspond to the perfect matching of $P$ and will be
called its \emph{matching blocks}. In the $i$th block, let $x_i$ be
the endpoint of greater depth in $T$, and let $y_i$ be the other
endpoint. We call $x_i$ the \emph{representative} of the block.
Comparability implies that $y_i$ is a proper ancestor of $x_i$.
The tuple $\vx=(x_1,\ldots,x_r)$ is the
\emph{representative sequence} of $P$. Once $\vx$ is fixed,
there are at most $2t$ choices for each $y_i$, and the $i$th block
can appear as either $(x_i,y_i)$ or $(y_i,x_i)$ along the orientation
of $P$. Thus each representative sequence determines at most
$(4t)^r$ ordered paths.

\begin{lemma}\label{lem:exceptions}
Set $M=4t+4$. All but $O_r(t^{r+2}n^{r-1})$ ordered copies of
$P_{2r}$ in $G$ satisfy the following two conditions.
\begin{enumerate}[label=\textup{(\roman*)}]
\item The representatives $x_1,\ldots,x_r$ are pairwise
incomparable.
\item Let $H$ be the set of vertices that are ancestors of at least
two representatives. For each $i$, define
\[
\begin{aligned}
 U_i&=N_G(x_i)\cap H,\\
 A_i&=\{a\in U_i: |N_G(a)\cap N_G(b)|\ge M
                     \text{ for every }b\in U_i\}.
\end{aligned}
\]
If $a\in H$ is adjacent to $x_i$ along the path, then $a\in A_i$.
\end{enumerate}
\end{lemma}

\begin{proof}
First consider paths that fail \textup{(i)}. Choose distinct indices
$i,j$ such that $x_i\in\Anc(x_j)$. After choosing all
representatives other than $x_i$, there are at most $L$ choices for
$x_i$. Each representative sequence determines at most $(4t)^r$
ordered paths, so the number of such paths is
\[
 O_r(n^{r-1}Lt^r)=O_r(t^{r+1}n^{r-1}).
\]

We may therefore assume that the representatives are pairwise
incomparable. If $a\in U_i$, then $a$ is comparable with $x_i$ and
is an ancestor of another representative. If $a$ were equal to
$x_i$ or a descendant of $x_i$, then $x_i$ would be an ancestor of
that representative, a contradiction. Thus every vertex of $U_i$
lies on the proper ancestor chain of $x_i$.

Suppose that \textup{(ii)} fails. Choose a vertex
$a\in U_i\setminus A_i$ adjacent to $x_i$ along the path. There is
a vertex $b\in U_i$ such that
$|N_G(a)\cap N_G(b)|<M$, where $b=a$ is allowed. Of $a,b$, take the
one of greater depth, taking $a$ if they coincide. This vertex
belongs to $H$, and hence is also an ancestor of some $x_j$ with
$j\ne i$. Since $a,b$ lie on the same ancestor chain, both belong
to $\Anc(x_j)$.

Choose $i,j$ and all representatives other than $x_i$. There are at
most $L^2$ ordered pairs $(a,b)$ in $\Anc(x_j)$ with
fewer than $M$ common neighbors. Since $x_i$ is a common neighbor
of $a$ and $b$, there are at most $M-1$ choices for $x_i$. Moreover,
$a$ belongs to the path and is not a representative, so $a=y_k$
for some $k$. After choosing $k$ and the order of its block, only
$r-1$ blocks remain to be determined. Consequently, the number of
paths satisfying \textup{(i)} but not \textup{(ii)} is
\[
 O_r(n^{r-1}L^2Mt^{r-1})=O_r(t^{r+2}n^{r-1}).
\]
Combining the two estimates proves the lemma.
\end{proof}

\subsection{Block arrangements and path extensions}

In the remainder of this section, we consider only the paths
retained in Lemma~\ref{lem:exceptions}. Fix a pairwise incomparable
representative sequence $\vx$, retain the notation
$H,U_i,A_i$, and set
\[
 S=\bigcup_{i=1}^r A_i,\qquad s=|S|.
\]
These sets depend only on $G,T$, and $\vx$, independently of
the choices of the vertices $y_i$ and the orders within the
matching blocks. Since the definition of $A_i$ allows $b=a$,
every vertex of $A_i$ has at least $M$ neighbors. Any two vertices
of the same $A_i$ have at least $M$ common neighbors.

\begin{lemma}\label{lem:Ai}
For every $1\le i\le r$, we have $|A_i|\le t-1$.
\end{lemma}

\begin{proof}
Suppose that $A_i$ contains a set $U$ of size $t$. Since
$\tau(G)>t$, the graph $G-U$ has a component containing an edge.
By the connectedness of $G$, this component contains a vertex
$v$ adjacent to some $a_1\in U$. Choose a neighbor $u$ of $v$ in
the same component, and order the vertices of $U$ as
$a_1,\ldots,a_t$.

For $j<t$, successively choose
$b_j\in N_G(a_j)\cap N_G(a_{j+1})$, and finally choose
$b_t\in N_G(a_t)$. Choose these vertices to be distinct and to
avoid $U\cup\{u,v\}$. At each step there are at least $M$
candidates and at most $2t+1$ vertices to avoid. Then
\[
 u-v-a_1-b_1-a_2-b_2-\cdots-a_t-b_t
\]
is a copy of $P_{2t+2}$, a contradiction.
\end{proof}

A vertex of a matching block that does not belong to $H$ lies on
the ancestor chain of the representative of that block and of no
other representative. Two such vertices from different blocks
are incomparable, since otherwise the shallower one would
belong to $H$. Thus every edge joining consecutive matching
blocks has an endpoint in $H$.

When $y_i\in H$, write $X$ for a block ordered as $(x_i,y_i)$
and $Y$ for a block ordered as $(y_i,x_i)$. Write $D$ for a block
with $y_i\notin H$, allowing either order. No representative
belongs to $H$. Therefore a block following $Y$ or $D$ must be
$Y$, and a block preceding $D$ must be $X$. The block sequence
has one of the following two forms:
\[
\begin{array}{ll}
 \mathrm{I}:&X^jY^{r-j}\quad(0\le j\le r),\\[2pt]
 \mathrm{II}:&X^{i-1}DY^{r-i}\quad(1\le i\le r).
\end{array}
\]
For a retained path $P$, let $h=|V(P)\cap H|$.
Lemma~\ref{lem:exceptions} implies that every vertex of $P$ in
$H$ belongs to the set $A_i$ associated with its block. Since
$S\subseteq H$, it follows that
$V(P)\cap H=V(P)\cap S$. We have $h=r$ for paths of type~I and
$h=r-1$ for paths of type~II.

For a related use of common neighbors to extend paths, see
Zhao and Wang~\cite{ZhaoWangOdd}.

\begin{lemma}\label{lem:extension}
Paths of type~I satisfy $s\le t$, and paths of type~II satisfy
$s\le t-1$. For every retained path $P$, all vertices of
$S\setminus V(P)$ can be inserted into $P$, with one additional
vertex introduced for each inserted vertex. The additional
vertices can be chosen to avoid any prescribed set of at most
$2t+1$ vertices. For a path of type~II, the internal edge of the
$D$ block is preserved by these insertions.
\end{lemma}

\begin{proof}
Choose any set of at most $t+1-r$ vertices from
$S\setminus V(P)$. For each chosen vertex $z$, select an index
$i$ with $z\in A_i$ and assign $z$ to $x_i$. Suppose that
$z_1,\ldots,z_k$ are assigned to $x_i$, where $k\ge1$.

If $x_i$ has a neighbor $a\in H$ along $P$, then
$a\in A_i$ by Lemma~\ref{lem:exceptions}. Replace the edge
$ax_i$ by
\[
 a-w_1-z_1-w_2-z_2-\cdots-w_k-z_k-x_i,
\]
where each $w_j$ is a common neighbor of the vertices on its
two sides. If $x_i$ has no neighbor in $H$ along $P$, then it
must be the representative of a $D$ block and an endpoint of
$P$. Extend $P$ from this endpoint by the sequence
$z_1,w_1,\ldots,z_k,w_k$. Here each $w_j$ for $j<k$ is a common
neighbor of $z_j,z_{j+1}$, while $w_k$ need only be adjacent to
$z_k$.

The edges replaced for different representatives are distinct,
and none is the internal edge of the $D$ block. When choosing
the vertices $w_j$, avoid the original path, all assigned
vertices, previously chosen additional vertices, and the
prescribed set. The number of vertices to avoid is at most
\[
 2r+2(t+1-r)+(2t+1)=4t+3<M.
\]
Every choice has at least $M$ candidates, so all insertions can
be performed while keeping the resulting path simple.

If $s-h\ge t+1-r$, choosing exactly $t+1-r$ vertices produces
a path on $2r+2(t+1-r)=2t+2$ vertices, a contradiction. Hence
$s-h\le t-r$. Substituting $h=r$ and $h=r-1$ gives the two
bounds on $s$. The same construction now applies to all
$s-h$ vertices of $S\setminus V(P)$, proving the remaining
assertions.
\end{proof}

\subsection{Counting paths with a fixed representative sequence}

When $t=r$, Lemma~\ref{lem:extension} and $s\ge h$ imply that
$s=r$ for type~I and $s=r-1$ for type~II. Thus a fixed
representative sequence can occur in at most one of the two
types. When $t>r$, these ranges may overlap. We must then count
both types simultaneously and use $t-s$ to bound the choices
for the $D$ block.

If $b$ is the parent of $x$ in $T$ and $c$ is the parent of
$b$, call $c$ the grandparent of $x$. Let $W$ consist of the
vertices $x$ that have a grandparent $c$, satisfy
$xc\in E(G)$, and admit no simple $x$--$c$ path of length
three in $G[V(T_c)]$.

\begin{lemma}\label{lem:private-chain}
We have $|W|\le n/2$. Fix a representative sequence
$\vx$ and an index $i$, and suppose that there is a
retained path of type~II with representative sequence
$\vx$ whose $i$th block is $D$. Set $x=x_i$ and
$d=t-s$. Among all such paths, there are at most $2d$ possible
choices for $y_i$. If $x\notin W$, there are at most $2d-1$
choices.
\end{lemma}

\begin{proof}
Map every vertex of $W$ to its parent. If distinct vertices
$x,z\in W$ have the same parent $b$ and grandparent $c$, then
$x-b-z-c$ is a path of length three in $G[V(T_c)]$, a
contradiction. Suppose that both $x$ and its parent $b$ belong
to $W$. Let $c$ be the grandparent of $x$, and let $a$ be the
parent of $c$. Then $b-x-c-a$ is a path of length three in
$G[V(T_a)]$, contradicting $b\in W$. Thus the parent map is
an injection from $W$ into $V(G)\setminus W$, proving
$|W|\le n/2$.

Choose a path $P$ satisfying the hypotheses and write $y=y_i$.
Lemma~\ref{lem:extension} gives $d\ge1$. Since $y\notin H$ is
an ancestor of $x$, the subtree $T_y$ contains no other
representative and no vertex of $H$. Consequently,
\[
 V(T_y)\cap V(P)=\{x,y\},\qquad V(T_y)\cap S=\varnothing.
\]
Let $Q$ be any simple $x$--$y$ path in $G[V(T_y)]$, and let
$k$ be its length. By Lemma~\ref{lem:extension}, all
$s-r+1$ vertices of $S\setminus V(P)$ can be inserted into
$P$ while choosing the additional vertices outside $V(Q)$,
since $|V(Q)|\le2t+1$. The resulting path has $2s+2$
vertices and still contains the edge $xy$. Replacing this
edge by $Q$ again gives a simple path. Hence
\[
 2s+2+(k-1)\le2t+1,\qquad k\le2d.
\]
In particular, taking $Q$ to be the tree path shows that $y$
must be one of the first $2d$ proper ancestors of $x$.

If there are $2d$ possible choices for $y$, then the ancestors
at distances $2$ and $2d$ are both possible choices. The
former implies that $x$ is adjacent to its grandparent $c$.
For the latter choice, suppose that $G[V(T_c)]$ contains an
$x$--$c$ path of length three. Concatenate this path with the
tree path from $c$ to $y$. The two paths meet only at $c$, so
their concatenation is an $x$--$y$ path of length $2d+1$ in
$G[V(T_y)]$, a contradiction. When $d=1$, the second tree
path consists only of the vertex $c=y$. Thus $x\in W$,
which proves the improved bound for $x\notin W$.
\end{proof}

We now combine the preceding bounds to count the retained paths
with a fixed representative sequence.

Let $R(\vx)$ be the number of retained ordered paths
with representative sequence $\vx$, and set
$R(\vx)=0$ if no such path exists. Define
$\varepsilon(\vx)=1$ when $x_1\notin W$ and
$\varepsilon(\vx)=0$ otherwise.

\begin{proof}[Proof of Lemma~\ref{lem:gap}]
Write $\varepsilon=\varepsilon(\vx)$. We show that,
for every $\vx\in V(G)^r$,
\begin{equation}\label{eq:sequence-bound}
 R(\vx)\le\alpha-2\varepsilon\beta.
\end{equation}
It suffices to consider $R(\vx)>0$.

If $s=t$, Lemma~\ref{lem:extension} allows only paths of
type~I. There are at most $r+1$ block arrangements.
By Lemmas~\ref{lem:exceptions} and~\ref{lem:Ai}, the vertex
$y_1$ belongs to $A_1$ and has at most $t-1$ choices. The
remaining $r-1$ positions are filled by distinct vertices of
$S\setminus\{y_1\}$. Thus
\[
 R(\vx)
 \le(r+1)(t-1)(t-1)_{r-1}
 =\alpha-(r+1)\beta,
\]
which implies \eqref{eq:sequence-bound}.

Suppose now that $s<t$, and set $d=t-s$. There are at most
$(r+1)(s)_r$ paths of type~I. For type~II, there are $r$
possible positions for the $D$ block, two orders for that
block, and at most $(s)_{r-1}$ ways to place the vertices of
$H$ in the other blocks. By Lemma~\ref{lem:private-chain},
there are at most $2d$ choices for $y_i$ at any fixed
position $i$. When $i=1$ and $\varepsilon=1$, this bound
improves to $2d-1$. Combining the two types gives
\[
 R(\vx)
 \le(r+1)(s)_r+2(2rd-\varepsilon)(s)_{r-1}.
\]
Set $F_j=(j)_{r-1}$. Since
$(j+1)_r-(j)_r=rF_j$, we obtain
\[
\begin{aligned}
 \alpha-R(\vx)
 &\ge r(r+1)\sum_{j=s}^{t-1}F_j
       -(4rd-2\varepsilon)F_s\\
 &=r(r+1)\sum_{j=s}^{t-1}(F_j-F_s)
       +[r(r-3)d+2\varepsilon]F_s\\
 &\ge2\varepsilon(F_{t-1}-F_s)+2\varepsilon F_s
 =2\varepsilon\beta.
\end{aligned}
\]
For the last inequality, use $F_j\ge F_s$ and $r\ge3$,
retaining only the last term of the sum. When $r=3$ and
$s=t-1$, both the sum and $r(r-3)d$ vanish. In this case the
strict deficit is supplied by the bound $2d-1$ in
Lemma~\ref{lem:private-chain}.

Since $|W|\le n/2$, at least $n^r/2$ sequences in $V(G)^r$
satisfy $\varepsilon(\vx)=1$. Sum
\eqref{eq:sequence-bound} over all sequences and add the
exceptional paths from Lemma~\ref{lem:exceptions}. This gives
\[
\begin{aligned}
 \phat(G)
 &\le\sum_{\vx\in V(G)^r}R(\vx)
       +O_r(t^{r+2}n^{r-1})\\
 &\le(\alpha-\beta)n^r+O_r(t^{r+2}n^{r-1}),
\end{aligned}
\]
as required.
\end{proof}

\section{The exact extremal result and stability}
\label{sec:proofs}

\subsection{Comparing connected components}

To handle disconnected graphs, we compare the number of ordered paths
per vertex in their connected components.

\begin{lemma}\label{lem:density}
The function $f(n)/n$ is nondecreasing on the integers $n\ge t$.
Moreover, for every $n\ge t+r$,
\[
 \frac{f(n-1)}{n-1}<\frac{f(n)}{n}.
\]
\end{lemma}

\begin{proof}
The sum of the terms with $j=0,1$ in
Proposition~\ref{prop:candidate}, divided by $n$, is
\[
 (t)_{2r-1}
 \left(2r-\frac{(2r-1)(t+1)}{n}\right),
\]
which is nondecreasing in $n$. For $j\ge2$, the quantity
$(n-t)_j/n$ is zero when $t\le n<t+j$. For $n\ge t+j$, it equals
\[
 \left(1-\frac{t}{n}\right)
 \prod_{a=1}^{j-1}(n-t-a),
\]
and every factor is positive and strictly increasing. Hence each
summand in $f(n)/n$ with $j\ge2$ is nondecreasing. The coefficient of
the $j=r$ term is $\alpha>0$, and for $n\ge t+r$ this term is
strictly larger at $n$ than at $n-1$. The lemma follows.
\end{proof}

\begin{proof}[Proof of Theorem~\ref{thm:main}]
Suppose first that $n\ge t+r$. Since
\[
 (n-t)_r=n^r+O_r(tn^{r-1})
 \quad\text{and}\quad
 \alpha=O_r(t^r),
\]
retaining only the $j=r$ term in
Proposition~\ref{prop:candidate} gives
\[
 \frac{f(n)}{n}
 \ge\alpha\frac{(n-t)_r}{n}
 \ge\alpha n^{r-1}-O_r(t^{r+1}n^{r-2}).
\]

Let $G$ be an arbitrary $n$-vertex $P_{2t+2}$-free graph, and let $J$
be a connected component of $G$. Write $n_J=|V(J)|$.
If $n_J<t$, completing $J$ to a clique and applying
Lemma~\ref{lem:density} yields
\[
 \frac{\phat(J)}{n_J}
 \le (n_J-1)_{2r-1}
 \le (t-1)_{2r-1}
 =\frac{f(t)}{t}
 <\frac{f(n)}{n}.
\]
If $n_J\ge t$ and $\tau(J)\le t$, then $J$ is a spanning subgraph
of $S_{n_J,t}$, so
\[
 \frac{\phat(J)}{n_J}
 \le\frac{f(n_J)}{n_J}
 \le\frac{f(n)}{n}.
\]
By Lemma~\ref{lem:density}, the last inequality is strict whenever
$n_J<n$.

It remains to consider components with $\tau(J)>t$. Applying
Lemma~\ref{lem:gap} to $J$ and using $n_J\le n$, we obtain
\[
 \begin{aligned}
 \frac{\phat(J)}{n_J}
 &\le (\alpha-\beta)n_J^{r-1}
       +O_r(t^{r+2}n_J^{r-2})\\
 &\le (\alpha-\beta)n^{r-1}
       +O_r(t^{r+2}n^{r-2}).
 \end{aligned}
\]
Since $t\ge r$, we have $t-r+1\ge t/r$, and hence
\[
(t/r)^{r-1}\le \beta\le t^{r-1}.
\]
Combining this estimate with the lower bound for $f(n)/n$, we obtain
\[
 \begin{aligned}
 \frac{f(n)}{n}-\frac{\phat(J)}{n_J}
 &\ge\beta n^{r-1}-O_r(t^{r+2}n^{r-2})\\
 &=\beta n^{r-1}\bigl(1-O_r(t^3/n)\bigr).
 \end{aligned}
\]
Choose $c_r\ge1$, depending only on $r$, sufficiently large that
the absolute value of the error inside the parentheses is at most
$1/2$ whenever $n\ge c_rt^3$. This condition also ensures
$n\ge t+r$. The last difference is then at least
$\beta n^{r-1}/2>0$.

Every path lies entirely in a connected component. Multiplying the
preceding component bounds by $n_J$ and summing, we obtain
$\phat(G)\le f(n)$. If equality holds, then $G$ must be connected
and satisfy $\tau(G)\le t$. We may therefore regard $G$ as a spanning
subgraph of $S_{n,t}$. By Proposition~\ref{prop:candidate}, omitting
any edge of $S_{n,t}$ decreases the number of copies of $P_{2r}$.
Consequently, $G\cong S_{n,t}$. Conversely, $S_{n,t}$ is
$P_{2t+2}$-free and attains the bound. Dividing the ordered path count
by two proves~\eqref{eq:exact-formula}.
\end{proof}

\subsection{Graphs close to the extremal count}

\begin{proof}[Proof of Theorem~\ref{thm:stability}]
Fix $r$ and $t$. By Theorem~\ref{thm:main} and the hypothesis,
\[
 \phat(G_n)\ge (\alpha-o(1))n^r.
\]
For each connected component $J$ of $G_n$, write $n_J=|V(J)|$.
Choose $J$ so that $\phat(J)/n_J$ is maximal. This maximum is at
least the average weighted by the component orders, and hence
\[
 \frac{\phat(J)}{n_J}
 \ge\frac{\phat(G_n)}{n}
 \ge (\alpha-o(1))n^{r-1}.
\]
In particular, $n_J\to\infty$. If $\tau(J)>t$ along an infinite
subsequence, Lemma~\ref{lem:gap} bounds the same ratio by
\[
 (\alpha-\beta)n^{r-1}+O_{r,t}(n^{r-2}),
\]
contradicting $\beta>0$. Thus, for all sufficiently large $n$, the
component $J$ has a vertex cover $U$ of size $t$.

Complete $U$ to a clique and add all missing edges between $U$ and
$V(J)\setminus U$, obtaining $S_{n_J,t}$. Since
\[
 (\alpha-o(1))n^{r-1}
 \le\frac{\phat(J)}{n_J}
 \le\frac{f(n_J)}{n_J}
 =\alpha n_J^{r-1}+O_{r,t}(n_J^{r-2}),
\]
we have $n_J=n-o(n)$, and consequently
\[
 f(n_J)-\phat(J)=o(n^r).
\]

Suppose an edge $ab$ is missing from $J[U]$. In $S_{n_J,t}$, consider
the ordered paths using exactly $r$ vertices of $U$, whose ordered
sequence of clique vertices begins with $a,b$. Leave the gap between
$a$ and $b$ empty, and place distinct vertices of $V(J)\setminus U$
in the remaining $r$ gaps. All these paths contain $ab$ and are absent
from $J$. Hence
\[
 f(n_J)-\phat(J)
 \ge (t-2)_{r-2}(n_J-t)_r
 =\Theta_{r,t}(n^r),
\]
a contradiction. Therefore $J[U]$ is complete.

For each missing edge $va$ with $v\in V(J)\setminus U$ and $a\in U$,
consider the ordered paths in $S_{n_J,t}$ beginning with $v,a$ and
alternating between the two parts. There are exactly
\[
 (t-1)_{r-1}(n_J-t-1)_{r-1}
\]
such paths. Distinct missing edges give disjoint families of ordered
paths, since their first edges differ. If $m_0$ denotes the number of
missing edges between the two parts, then
\[
 m_0(t-1)_{r-1}(n_J-t-1)_{r-1}
 \le f(n_J)-\phat(J)=o(n^r),
\]
so $m_0=o(n)$. It follows that all but $o(n)$ vertices of
$V(J)\setminus U$ are adjacent to every vertex of $U$. Since $J-U$
is independent and no vertex outside $J$ is adjacent to a vertex of
$U$, the common neighborhood of the clique $U$ is an independent set
of size $n-o(n)$. Taking $U$ together with this common neighborhood
gives the required induced copy of $S_{m,t}$, where $m=n-o(n)$.
\end{proof}

\section{Concluding remarks}\label{sec:conclusion}

For $3\le r<\ell$, we have determined
$\ex(n,P_{2r},P_{2\ell})$ for all sufficiently large $n$ and proved
that $K_{\ell-1}\vee I_{n-\ell+1}$ is the unique extremal graph.
We also establish a stability result: for fixed $r$ and $\ell$,
every near-extremal $n$-vertex $P_{2\ell}$-free graph contains
an induced copy of $S_{m,\ell-1}$ with $m=n-o(n)$.

Let $n_0(r,\ell)$ be the least integer such that both
\eqref{eq:exact-formula} and the uniqueness assertion in
Theorem~\ref{thm:main} hold for every $n\ge n_0(r,\ell)$. Our proof
gives $n_0(r,\ell)=O_r(\ell^3)$. If $n=2\ell-1$, then $K_n$ is
$P_{2\ell}$-free and $S_{n,\ell-1}$ is a proper spanning subgraph
of $K_n$. Every missing edge belongs to a copy of $P_{2r}$ in $K_n$,
so $n_0(r,\ell)\ge2\ell$. This leads to the following question.

\begin{question}\label{que:threshold}
For every fixed integer $r\ge3$, does there exist a constant $b_r$
such that $n_0(r,\ell)\le b_r\ell$ for every integer $\ell>r$?
\end{question}

\section*{Acknowledgments}
This research was supported by the National Key R\&D Program of China under grant number 2024YFA1013900, the National Natural Science Foundation of China under grant number 12471327.

\section*{Declaration on the use of generative AI}

During the preparation of this manuscript, the authors used
ChatGPT (OpenAI) to assist in simplifying proofs, checking
calculations, and polishing the language. All mathematical
arguments and results were independently verified by the
authors, who reviewed and revised the manuscript and take
full responsibility for its contents.


{\small
\begin{thebibliography}{10}

\bibitem{AlonShikhelman}
N. Alon and C. Shikhelman,
\newblock Many $T$ copies in $H$-free graphs,
\newblock \emph{J. Combin. Theory Ser. B} 121 (2016), 146--172.

\bibitem{ErdosGallai}
P. Erd\H{o}s and T. Gallai,
\newblock On maximal paths and circuits of graphs,
\newblock \emph{Acta Math. Acad. Sci. Hungar.} 10 (1959), 337--356.


\bibitem{FaudreeSchelp}
R. J. Faudree and R. H. Schelp,
\newblock Path Ramsey numbers in multicolorings,
\newblock \emph{J. Combin. Theory Ser. B} 19 (1975), no.~2, 150--160.

\bibitem{GerbnerPalmer}
D. Gerbner and C. Palmer,
\newblock Survey of generalized Tur\'an problems---counting subgraphs,
\newblock \emph{Electron. J. Combin.}, Dynamic Survey DS27 (2026),
1--60.


\bibitem{GyoriSaliaTompkinsZamora}
E. Gy\H{o}ri, N. Salia, C. Tompkins, and O. Zamora,
\newblock The maximum number of $P_\ell$ copies in $P_k$-free graphs,
\newblock \emph{Discrete Math. Theor. Comput. Sci.} 21 (2019), no.~1,
Article~14, 1--21.




\bibitem{ZhaoWangOdd}
X. Zhao and Y. Wang,
\newblock Counting cycles in graphs with bounded circumference,
\newblock Preprint,
\href{https://arxiv.org/abs/2607.10779v2}
{\mbox{arXiv:2607.10779v2}}, 2026.

\end{thebibliography}
}
\end{document}